\documentclass[11pt]{article}
\usepackage[T1]{fontenc}
\usepackage[utf8]{inputenc}
\usepackage{lmodern,amsmath,amssymb,amsthm,mathtools}
\usepackage[margin=1in]{geometry}
\usepackage{microtype,enumitem,xcolor}
\usepackage[colorlinks=true,linkcolor=blue!50!black,citecolor=blue!50!black,urlcolor=blue!50!black]{hyperref}
\newtheorem{theorem}{Theorem}[section]
\newtheorem{lemma}[theorem]{Lemma}
\newtheorem{proposition}[theorem]{Proposition}
\newtheorem{corollary}[theorem]{Corollary}
\theoremstyle{remark}

\newcommand{\C}{\mathbb C}\newcommand{\R}{\mathbb R}\newcommand{\Z}{\mathbb Z}
\newcommand{\dd}{\,d}

\newcommand{\dist}{\operatorname{dist}}\newcommand{\Rea}{\operatorname{Re}}
\newcommand{\Pone}{(P_1)}\newcommand{\Pt}{(\widetilde P_1)}\newcommand{\Qf}{\mathcal Q}
\setlist[enumerate,1]{label=(\roman*),itemsep=3pt,topsep=4pt}
\allowdisplaybreaks
\title{\bfseries Compactness of the $\bar\partial$-Neumann operator without\protect\\
property $(P)$}
\author{Yuan Yuan\\[0.6em]
Institute for Theoretical Sciences, Westlake University,\\
Hangzhou 310024, Zhejiang, China\\
\texttt{yuanyuan@westlake.edu.cn}}
\date{}
\begin{document}
\maketitle
\begin{abstract}
We construct a bounded pseudoconvex domain in $\mathbb C^2$ with smooth
boundary such that the $\bar\partial$-Neumann operator $N_1$ is compact,
but the boundary fails Catlin's property $(P_1)$.
The construction extends to every complex dimension $n\ge3$.
\end{abstract}


\section{Introduction}
Let $\Omega\Subset\mathbb C^n$ be a bounded pseudoconvex domain with smooth boundary. 
By the classical $L^2$ theory (cf. \cite{H65, FK72,CS01, S10}),  the complex Laplacian
$  \square=\bar\partial\bar\partial^*   +\bar\partial^*\bar\partial$ 
on $(0, 1)$-forms has a bounded inverse  $N_1$, called the $\bar\partial$-Neumann operator. 
In the study of the Sobolev estimates, Kohn and Nirenberg \cite{KN65} were led to investigate compactness of the $\bar\partial$-Neumann operator 
 and the characterization of compactness via the boundary geometry has seen become a fundamental problem in several complex variables and partial differential equations.

Catlin introduced a potential-theoretic sufficient condition for
compactness of $N_1$, called property $(P_1)$ \cite{C83}.  
A compact set $F \subset\mathbb C^n$ satisfies $(P_1)$ if, for every $M>0$, there are a
neighborhood $U_M$ of $F$ and a function
$\lambda_M\in C^2(U_M)$ such that $0\leq\lambda_M\leq1$ and the smallest eigenvalue of $\left(
\partial\bar\partial \lambda_M \right)_{n \times n}$ is at least $M$ on $U_M$. 
 McNeal introduced another sufficient condition, called property
$(\widetilde P_1)$, replacing the uniform boundedness by a
self-bounded-gradient condition \cite{McNeal}. 
More precisely, for a real function
$f\in C^2(U)$, where $U\subset\mathbb C^n$ is open, write
\[
 H_f(Z;\xi)=\sum_{j,l=1}^n
 \frac{\partial^2 f}{\partial z_j \partial \bar z_l}(Z)\xi_j\overline{\xi_l},\quad
 \Qf_f(Z;\xi)=H_f(Z;\xi)-|\partial f(Z)(\xi)|^2.
\]
Then the smallest eigenvalue of $\left(
\partial\bar\partial \lambda_M \right)_{n \times n}$ is at least $M$  if and only if $H_{\lambda_M}(Z;\xi)\ge M|\xi|^2$
for every $\xi\in\mathbb C^n$. 
 A compact set $F\subset\mathbb C^n$
satisfies property $\Pt$ if, for every $M>0$, there are a neighborhood
$U_M$ of $F$ and a real function $\lambda_M\in C^2(U_M)$ such that
\[
H_{\lambda_M}(Z;\xi)\ge M|\xi|^2, \quad  \Qf_{\lambda_M}(Z;\xi) \geq 0\]
for every $\xi\in\mathbb C^n$.
In particular, if $K$ satisfies property $(P_1)$, then $K$ satisfies property $(\widetilde P_1)$. 
Compactness of the \(\bar\partial\)-Neumann operator has since been studied extensively (cf. \cite{HI97, M98, S04, SS06, FQZ21, FZ22, Z24, NZ26, F26}).

It has been mysterious for a long time whether compactness of $N_1$ on $\Omega$ also implies that $b\Omega$ satisfies property $(P_1)$. 
On bounded convex domains, Fu and Straube proved the equivalence among compactness of $N_1$, boundary satisfying property $(P_1)$ as well as the absence of nontrivial boundary analytic disc \cite{FS98,FS01} (in fact, they proved more general results for $(0, q)$-forms).  Zimmer subsequently generalized this result to domains with bounded intrinsic geometry \cite{Z21}. Using Schr\"odinger operators theory, Christ and Fu proved that, for smoothly
bounded complete Hartogs domains in $\mathbb C^2$, compactness of $N_1$ is also equivalent
to property $(P_1)$ \cite{ChristFu}. More recently, bounded pseudoconvex complete Reinhardt domains  in $\mathbb{C}^3$  with smooth boundary were constructed in \cite{WYZ26}
such that $N_1$ is compact
although the boundary contains a nontrivial analytic disc and thus both property
$(P_1)$ and $(\widetilde P_1)$ fails. In fact, for any dimension at least 3, the example with the same property can be constructed using the similar idea. 
On the other hand, it is known that  compactness of $N_1$ rules out boundary analytic
discs for domains in $\mathbb C^2$  (attributed to David Catlin, cf. Proposition 9  in \cite{FS01}). However, it is still unknown whether compactness of $N_1$ implies that property $(P_1)$ in dimension 2. We answer this question in this paper. In fact, we obtain the following theorem. 

\begin{theorem}\label{thm:main}
For every integer $n \geq 2$, 
there exists a bounded pseudoconvex domain
$\Omega\subset\mathbb C^n$ with smooth boundary such that the $\bar\partial$-Neumann operator $N_1$ on $\Omega$ is compact and $b\Omega$ does not satisfy Catlin's property $\Pone$.
\end{theorem}

We briefly explain the construction as follows. 
We begin with logarithmic coverings of punctured squares and impose
moment conditions that yield arbitrarily large Dirichlet spectral gaps. 
Encoding the admissible logarithm branches in a single fiber coordinate
produces a compact set $K$ on the boundary of a Hartogs domain in
$\mathbb C^2$ and the polynomial convexity of $K$ is established using holomorphic
functions recovering the logarithm coordinates.
 The classical plurisubharmonic perturbation argument due to Catlin-Sibony-Forstnerič 
 then yields a bounded
pseudoconvex domain with smooth boundary whose weakly pseudoconvex boundary 
locus is exactly $K$. Uniform harmonic barrier estimates on holomorphic curves approaching
$K$ rule out property $(P_1)$ by the maximum principle, while positive
resolvents associated with the spectral gaps provide weights establishing
property $(\widetilde P_1)$ on the boundary and hence compactness of $N_1$.
Once the example in $\mathbb{C}^2$ is constructed,  adding positive quadratic terms in the extra variables extends the construction to every higher complex dimension.

\section{The construction of the domain in $\mathbb{C}^2$}\label{sec:construction}

\subsection{Logarithmic coverings and a spectral estimate}\label{sec:spectral}
For $z\in\C$ and $r>0$, always write
$D(z,r)=\{\zeta\in\C:|\zeta-z|<r\}$ for the open disc centered at $z$ with radius $r$.
Set $Q=(-\frac{1}{2},\frac{1}{2})^2\subset\C$ and divide $Q$ into $m^2$ squares of side
$m^{-1}$, where $m$ is even. Denote their centers by $a_1,\ldots,a_{m^2}$.
For arbitrary numbers $0<\rho_j<\frac{1}{16m}$, set
\[
 Q_\rho=Q\setminus\bigcup_{j=1}^{m^2}\overline{D(a_j,\rho_j)},\quad
 X=\{(z,v_1,\ldots,v_{m^2}):z\in Q_\rho,\ e^{v_j}=-\frac{z-a_j}{a_j}\}.
\]
The projection $X\to Q_\rho$ is a covering with deck transformations
\[
 T_k(z,v)=(z,v+2\pi i k),\quad k\in\Z^{m^2}.
\]
Equip $X$ with the pulled-back
Euclidean metric and area measure. Define the open set by a moment bound:
\[
 S=S(m,B,\rho)=\left\{x\in X:\frac{1}{m^2}\sum_{j=1}^{m^2}|v_j(x)|^{\frac{1}{2}}<2B\right\},
\]
for $B>0$. 
The logarithmic coordinate $v$ is bounded on $S$, so $S$ is relatively
compact in the corresponding logarithmic covering of a neighborhood
of $\overline{Q_\rho}$.
 Define the first Dirichlet eigenvalue of $-\Delta$ on $S$
by 
\[
 \lambda_1(S)=\inf_{0\ne f\in H_0^1(S)}
 \frac{\int_S|\nabla f|^2\,\dd A}{\int_S|f|^2\,\dd A}.
\]
\begin{proposition}\label{lem:spectral}
For every $R>0$ there is an even integer $m_*=m_*(B,R)$ such that
$\lambda_1(S)>R$ for every even $m\ge m_*$ and every choice
$0<\rho_j<\frac{1}{16m}$. 
\end{proposition}

\begin{proof}
For $\xi\in[-\frac{1}{2},\frac{1}{2}]^{m^2}$ and
$u\in H_0^1(Q_\rho)$, set
\[
 q_\xi(u)=\int_{Q_\rho}|(\nabla_z-iA_\xi)u|^2\,\dd A,
\]
where $A_\xi=\sum_j\xi_j\,\dd\arg(z-a_j)$.
Let $
C_j=\left\{z\in\mathbb C:
|\Re(z-a_j)|<\frac{1}{2m},\quad
|\Im(z-a_j)|<\frac{1}{2m}\right\}$ be the cell centered at $a_j$, and let $q_{\xi,C_j}$
denote the energy restricted to $C_j\cap Q_\rho$ given by \[
q_{\xi,C_j}(u)
=\int_{C_j\cap Q_\rho}
   |(\nabla_z-iA_\xi)u|^2\,\mathrm dA.
\]
We first take $u\in C_c^\infty(Q_\rho)$ and extend it by zero through
$D(a_j,\rho_j)$, still denoting the extension by $u$.
For $\ell\ne j$, the function $\arg(z-a_\ell)$ has a smooth branch on
$C_j$. Choose such branches and set
\[
 \chi_j=\sum_{\ell\ne j}\xi_\ell\arg(z-a_\ell),
 \quad \widetilde u=e^{-i\chi_j}u.
\]
Then $A_\xi=\xi_j\,\dd\arg(z-a_j)+\dd\chi_j$ on $C_j\cap Q_\rho$, so
\[
 q_{\xi,C_j}(u)
 =\int_{C_j\cap Q_\rho}
   |(\nabla_z-i\xi_j\,\dd\arg(z-a_j))\widetilde u|^2\,\dd A,
 \quad |\widetilde u|=|u|.
\]
Set $D_j=D(a_j,\frac{1}{4m})$. Since
$\dist(\xi_j,\Z)=|\xi_j|$, the annular Aharonov--Bohm inequality
\cite[Lemma~3.2]{ChristFu} yields
\begin{equation}\label{bert3}
 \begin{aligned}
 q_{\xi,C_j}(u)
 &\ge\xi_j^2
   \int_{D_j\setminus\overline{D(a_j,\rho_j)}}
   \frac{|u|^2}{|z-a_j|^2}\,\dd A \ge16m^2\xi_j^2\int_{D_j}|u|^2\,\dd A,
 \end{aligned}
\end{equation}
where the last inequality uses $|z-a_j|\le\frac{1}{4m}$ on $D_j$ and the
zero extension through the hole.
For the estimate on the whole cell, let $g=|u|\in H^1(C_j)$ and write
$g_{C_j}=\frac{1}{|C_j|}\int_{C_j}g\,\mathrm dA$.
It follows from the Poincare's inequality on $C_j$ that
\[
 \int_{C_j}|g-g_{C_j}|^2\,\mathrm dA
 \le C m^{-2}\int_{C_j}|\nabla g|^2\,\mathrm dA.
\]
Moreover,
\[
 |D_j|\,|g_{C_j}|^2
 \le2\int_{D_j}|g|^2\,\mathrm dA+2\int_{D_j}|g-g_{C_j}|^2\,\mathrm dA.
\]
Since $\frac{|C_j|}{|D_j|}=16/\pi$, combining these estimates with
\[
 \int_{C_j}|g|^2\,\mathrm dA
 =\int_{C_j}|g-g_{C_j}|^2\,\mathrm dA+|C_j|\,|g_{C_j}|^2
\]
yields
\[
 \int_{C_j}|g|^2\,\mathrm dA
 \le C\left(\int_{D_j}|g|^2\,\mathrm dA
               +m^{-2}\int_{C_j}|\nabla g|^2\,\mathrm dA\right),
\]
for some absolute constant $C>0$. It follows from the diamagnetic inequality
\cite[Lemma~3.1]{ChristFu} that
$\int_{C_j}|\nabla g|^2\,\mathrm dA\le q_{\xi,C_j}(u)$, and hence
\begin{equation}\label{bert4}
 \int_{C_j}|u|^2\,\mathrm dA
 \le C\left(\int_{D_j}|u|^2\,\mathrm dA+m^{-2}q_{\xi,C_j}(u)\right).
\end{equation}
It follows from (\ref{bert3}) and (\ref{bert4}) that
there exists an absolute constant $c>0$, independent of
$m$ and the hole radii, such that
\begin{equation}\label{eq:cover-S3}
 q_{\xi,C_j}(u)\ge cm^2\xi_j^2\int_{C_j}|u|^2\,\mathrm dA.
\end{equation}
By density, these estimates hold for every $u\in H_0^1(Q_\rho)$.

Fix $\Lambda>0$ and set
$E_\Lambda=\{\xi:\lambda_{\rm mag}(\xi)\le\Lambda\}$, where
$ \lambda_{\rm mag}(\xi) =\inf_{\substack{u\in H_0^1(Q_\rho)\\\|u\|_2=1}}q_\xi(u).$
For $\xi\in E_\Lambda$, choose $\|u\|_2=1$ with
$q_\xi(u)\le\Lambda+1$. Let $
g(z)=
\begin{cases}
|u(z)|,& z\in Q_\rho\\
0,& z\in\mathbb R^2\setminus Q_\rho
\end{cases}
$ denote the zero extension of $|u|$ to $\R^2$.
Then $g\in H^1(\R^2)$, $\|g\|_2=1$, and the diamagnetic inequality implies
\[
 \|\nabla g\|_2^2\le q_\xi(u)\le\Lambda+1.
\]
For a real function $h\in C_c^\infty(\R^2)$, it follows from the fundamental theorem of
calculus that
\[
 \begin{aligned}
 |h(x,y)|^2
 &\le2\int_\R|h(s,y)h_x(s,y)|\,\mathrm ds,\quad
 |h(x,y)|^2
 &\le2\int_\R|h(x,t)h_y(x,t)|\,\mathrm dt.
 \end{aligned}
\]
Multiplying these inequalities and integrating over $\R^2$, it follows from Fubini's
theorem and the Cauchy--Schwarz inequality that 
\[
 \begin{aligned}
 \|h\|_4^4
 &\le4\left(\int_{\R^2}|h h_x|\,\mathrm dA\right)
        \left(\int_{\R^2}|h h_y|\,\mathrm dA\right) \le4\|h\|_2^2\|h_x\|_2\|h_y\|_2 \\
       & \le2\|h\|_2^2\left(\|h_x\|_2^2+\|h_y\|_2^2\right)
  =2\|h\|_2^2\|\nabla h\|_2^2.
 \end{aligned}
\]
By density, this inequality holds for every real
$h\in H^1(\R^2)$. Applying to $g=h$, we have 
\[
 \|g\|_4^4\le2\|g\|_2^2\|\nabla g\|_2^2\le2(\Lambda+1).
\]
Since $|C_j|=m^{-2}$, H\"older's inequality yields
\[
 \sum_j\left(\int_{C_j}g^2\,\mathrm dA\right)^2
 \le\frac{1}{m^2}\int_{\R^2}g^4\,\mathrm dA
 \le\frac{2(\Lambda+1)}{m^2}.
\]
Let
\[
 I=\left\{j:\int_{C_j}g^2\,\mathrm dA\ge\frac{1}{2m^2}\right\}.
\]
The cells outside $I$ carry total mass at most $\frac{1}{2}$.
Since $\|g\|_2^2=1$, it follows from the Cauchy--Schwarz inequality that 
\[
 \begin{aligned}
 \frac{1}{4}
 &\le\left(\sum_{j\in I}\int_{C_j}g^2\,\mathrm dA\right)^2 \le |I|\sum_{j\in I}\left(\int_{C_j}g^2\,\mathrm dA\right)^2
 \le\frac{2(\Lambda+1)|I|}{m^2}.
 \end{aligned}
\]
Thus $|I|\ge\delta_\Lambda m^2$, where
$\delta_\Lambda=\frac{1}{8(\Lambda+1)}$.
Summing \eqref{eq:cover-S3} over $j\in I$ and using the definition of $I$
yields
\[
 \sum_{j\in I}\xi_j^2\le\frac{2(\Lambda+1)}{c}.
\]
Fix $0<\varepsilon<\frac{1}{2}$. It follows that at most
$\frac{2(\Lambda+1)}{c\varepsilon^2}$ indices $j\in I$
satisfy $|\xi_j|>\varepsilon$.
Thus, for sufficiently large $m$, at least $\frac{\delta_\Lambda m^2}{2}$
coordinates satisfy $|\xi_j|\le\varepsilon$. Taking the union over
subsets of $\lceil\frac{\delta_\Lambda m^2}{2}\rceil$ such coordinates yields
\begin{equation}\label{eq:cover-S5}
 |E_\Lambda|
 \le2^{m^2}(2\varepsilon)^{\lceil\frac{\delta_\Lambda m^2}{2}\rceil}
 \le\bigl[2(2\varepsilon)^{\frac{\delta_\Lambda}{2}}\bigr]^{m^2} \le e^{-Cm^2}
\end{equation}
for every $C>0$ and for all sufficiently large even $m$, uniformly in the hole radii, since $\varepsilon$ can be arbitrarily small.

Using principal arguments $\theta_j\in[-\pi,\pi]$, write
$v_j=\log\left|-\frac{z-a_j}{a_j}\right|+i(\theta_j+2\pi k_j)$.
Then we have 
\[
 \sum_j|k_j|^{\frac{1}{2}}\le \sum_j 
\left(\frac{|v_j|}{2\pi}+\frac{1}{2}\right)^{\frac{1}{2}}
\le \sum_j  \left[(2\pi)^{-\frac{1}{2}}|v_j|^{\frac{1}{2}}+2^{-\frac{1}{2}}\right] \le2m^2(B+1).
\]
Let \(N_m\) be the number of distinct integer vectors $k=(k_1,\ldots,k_{m^2})\in\mathbb Z^{m^2}$
that occur for points of \(S\). In particular, over any fixed base point \(z\), \(S\) contains at most \(N_m\) points.
Summing \[
\mathbf 1_{\{\sum_j\sqrt{|k_j|}\le2m^2(B+1)\}}
\le
\exp\left(2m^2(B+1)-\sum_j\sqrt{|k_j|}\right).
\]
over all \(k\in\mathbb Z^{m^2}\), we have 
\begin{equation}\label{alice7}
\begin{aligned}
N_m
&\le e^{2m^2(B+1)}
 \sum_{k\in\mathbb Z^{m^2}}
 \prod_{j=1}^{m^2}e^{-\sqrt{|k_j|}}=e^{2m^2(B+1)}
 \left(\sum_{\ell\in\mathbb Z}e^{-\sqrt{|\ell|}}\right)^{m^2} =e^{C_Bm^2},
\end{aligned}
\end{equation}
where $C_B=2(B+1)+
\log\left(\sum_{\ell\in\mathbb Z}e^{-\sqrt{|\ell|}}\right) < \infty$ depends only on $B$. 
Combining \eqref{eq:cover-S5} and (\ref{alice7}), we have 
\begin{equation}\label{bert}
N_m|E_\Lambda|\le e^{-m^2}.
\end{equation}

We now use the Bloch decomposition on $X$ associated with the deck group
$\Z^{m^2}$
(cf. \cite[Section~XIII.16]{ReedSimonIV} for  the classical Floquet--Bloch construction).  
For $f\in C_c^\infty(S)$, extend $f$ by zero to $X$ and define
\[
 \widehat f_\xi(z)
 =\exp\left(i\sum_j\xi_j\Im v_j(q)\right)
   \sum_{k\in\Z^{m^2}}e^{2\pi i k\cdot\xi}f(T_kq).
\]
It is easy to verify that  $\widehat f_\xi$ is independent of the choice of  $q\in X$ above $z$. Moreover, for every $q_0\in X$, there exist an
open neighborhood $\mathcal U$ of $q_0$ and a finite set
$\mathcal J \subset\Z^{m^2}$ such that $ f(T_kq)=0$ for every $q\in\mathcal U$ and every $k\notin \mathcal J$.
Thus, throughout $\mathcal U$, the sum involves only the fixed
finite set of indices \(\mathcal J\).
As a consequence, $\widehat f_\xi \in C_c^\infty(Q_\rho)$.
It then follows from $\dd\Im v_j=\dd\arg(z-a_j)$ that 
\begin{equation}\label{alice4}
 (\nabla_z-iA_\xi)\widehat f_\xi(z)
 =\exp\left(i\sum_j\xi_j\Im v_j(q)\right)
   \sum_{k\in\Z^{m^2}}e^{2\pi i k\cdot\xi}\nabla_z f(T_kq).
\end{equation}
For each fixed \(z\), applying Parseval formula to $\xi$, we have 
\[
\int_{[-\frac{1}{2},\frac{1}{2}]^{m^2}}|\widehat f_\xi(z)|^2\,\mathrm d\xi
=\sum_{k\in\mathbb Z^{m^2}}|f(T_kq)|^2.
\]
By $z$ integrating over $Q_\rho$, we have 
\begin{equation}\label{alice5}
\int_{[-\frac{1}{2},\frac{1}{2}]^{m^2}} \|\widehat f_\xi\|_2^2 \,\dd\xi = \int_{Q_\rho}
\sum_{k\in\mathbb Z^{m^2}}|f(T_kq)|^2\,\mathrm dA(z)
=\|f\|_{L^2(X)}^2.
\end{equation}
By (\ref{alice4}), \[
|(\nabla_z-iA_\xi)\widehat f_\xi(z)|^2
=
\left|\sum_k e^{2\pi i k\cdot\xi}\nabla_z f(T_kq)\right|^2. 
\]
Similarly, applying Parseval formula to $\xi$ and integrating $z$ over $Q_\rho$, we get 
\begin{equation}\label{alice6}
\int_{[-\frac{1}{2},\frac{1}{2}]^{m^2}} q_\xi(\widehat f_\xi)\,\dd\xi =\int_{Q_\rho} \int_{[-\frac{1}{2},\frac{1}{2}]^{m^2}}  |(\nabla_z -iA_\xi)\widehat f_\xi(z)|^2\,\mathrm d\xi {\rm d}A(z)
=\int_{Q_\rho} \sum_k|\nabla_z f(T_kq)|^2 {\rm d}A(z)= \|\nabla f\|_{L^2(X)}^2.
\end{equation}
By density,  every $f\in H_0^1(S)$ satisfies (\ref{alice5}) and (\ref{alice6}), with
$\widehat f_\xi\in H_0^1(Q_\rho)$ for almost every $\xi$.
Since at most $N_m$ terms \(f(T_kq)\) are nonzero, 
$$ |\widehat f_\xi(z)|^2
=\left|\sum_k e^{2\pi i k\cdot\xi}f(T_kq)\right|^2 \le N_m\sum_k
   \left|e^{2\pi i k\cdot\xi}f(T_kq)\right|^2 =N_m\sum_k|f(T_kq)|^2.
$$
It follows that 
$$\|\widehat f_\xi\|_{L^2(Q_\rho)}^2 \le N_m\int_{Q_\rho}\sum_k|f(T_kq)|^2\,\mathrm dA(z)=N_m\|f\|_{L^2(X)}^2,$$ uniformly in $\xi$. 
Take $\Lambda=2R+2$. 
Consequently,
\[
\int_{E_\Lambda}\|\widehat f_\xi\|_2^2\,\mathrm d\xi
\le N_m|E_\Lambda| \|f\|^2_{L^2(X)}.
\]
Then it follows from the Parseval formula, (\ref{bert}) and (\ref{alice5}) that 
\begin{equation}\label{bert1}
 \int_{\xi\notin E_\Lambda}\|\widehat f_\xi\|_2^2\,\mathrm d\xi
= \int_{[-\frac{1}{2},\frac{1}{2}]^{m^2}}\|\widehat f_\xi\|_2^2\,\mathrm d\xi  -\int_{E_\Lambda}\|\widehat f_\xi\|_2^2\,\mathrm d\xi \geq \left( 1- N_m|E_\Lambda| \right) \|f\|_{L^2(X)}^2 \geq \left(1-e^{-m^2} \right) \|f\|_{L^2(X)}^2.
\end{equation}
Moreover, for $\xi \not\in E_\Lambda$, 
\begin{equation}\label{bert2}
q_\xi(\widehat f_\xi)
\ge\Lambda\|\widehat f_\xi\|_2^2.
\end{equation}
It thus follows from (\ref{alice6}), (\ref{bert1}) and (\ref{bert2})  that 
\[
\begin{aligned}
\|\nabla f\|_{L^2(X)}^2
\ge\Lambda\int_{\xi\notin E_\Lambda}
                  \|\widehat f_\xi\|_2^2\,\mathrm d\xi \ge\Lambda(1-e^{-m^2})  \|f\|_{L^2(X)}^2.
\end{aligned}
\]
By taking the infimum over $f \in H_0^1(S)$, we have 
$\lambda_1(S)\ge\Lambda(1-e^{-m^2})>R$ for all sufficiently large even $m$. 
\end{proof}

\subsection{The initial Hartogs domain}\label{sec:geometry}

\paragraph{Choice of the grids.}
For each $k \geq 1$, let $ B_k=2^{k+8}, R_k=k,$ 
and let $m_k$ be the least positive even integer greater than every
previously chosen $m_j$, $1\le j<k$, for which the conclusion of
Proposition~\ref{lem:spectral} holds
with $(m,B,R)=(m_k,B_k,R_k)$ for every admissible choice of radii.
Let $\mathcal A_k=\{a_{k,1},\ldots,a_{k,m_k^2}\}$ be the corresponding
grid, whose elements are called grid points.
Every grid point is nonzero and has rational real and imaginary parts.

\paragraph{Inductive construction of the holes.}
Within each grid, order the points by increasing real coordinate and then
by increasing imaginary coordinate, and use the labels
$a_{k,1},\ldots,a_{k,m_k^2}$ in this order. Process these finite lists in the order $\mathcal A_1,\mathcal A_2,\ldots$ and the processing of the list 
$\mathcal A_k$ is called block $k$.

We construct closed discs $\overline{D(c_j,r_j)}$, called holes,
which are pairwise disjoint and compactly contained in $Q\setminus\{0\}$.
Their centers are grid points and hence belong to $\mathbb Q+i\mathbb Q$.

\emph{The first disc.}
Set
\[
 c_1=a_{1,1}=\left(-\frac{1}{2}+\frac{1}{2m_1}\right)(1+i).
\]
Choose the least positive integer $t_1$ such that, with
$r_1^2=2^{\frac{1}{2}-t_1}$, the disc $\overline{D(c_1,r_1)}$
is compactly contained in $Q\setminus\{0\}$ and
\[
 \frac{\log\frac{3}{|c_1|}}{\log\frac{3}{r_1}}\le\frac{1}{64}.
\]

\emph{The inductive step.}
Let $a$ be the next grid point in the prescribed order, and suppose that
the closed discs $\overline{D(c_i,r_i)}$, $1\le i\le N$, have already
been constructed. If
$a\in D(c_i,r_i)$ for some $i\le N$, leave the discs unchanged and
proceed to the next grid point. Otherwise, set $j=N+1$ and $c_j=a$.
Choose the least positive integer $t_j$ such that, with
$r_j^2=2^{\frac{1}{2}-t_j}$, the new disc $\overline{D(c_j,r_j)}$
satisfies the following conditions:
\begin{itemize}[leftmargin=*,itemsep=3pt,topsep=4pt]
\item $\overline{D(c_j,r_j)}\Subset Q\setminus\{0\}$;
\item $\overline{D(c_j,r_j)}\cap\overline{D(c_i,r_i)}=\varnothing$
for every $1\le i<j$;
\item \refstepcounter{equation}\label{eq:hole-radius-bound}%
$\displaystyle
\frac{\log\frac{3}{|c_j|}}{\log\frac{3}{r_j}}
\le 2^{-j-5}$.
\hfill\textup{(\theequation)}
\end{itemize}

Note that these choices are always possible. For every previous center $c_i$,
the squared distance $|a-c_i|^2$ is rational, whereas $r_i^2$ is
irrational. Thus a grid point outside the previous open discs cannot
lie on their boundary circles. 
Moreover, by taking $t_j$ sufficiently
large, all three conditions are satisfied. 

Since every grid point lies in the interior of exactly one hole, 
for $a\in\bigcup_{k\ge1}\mathcal A_k$, denote that
hole's index by $j(a)$. 
For each \(j\), let \(\kappa(j)\) be the index \(k\) of the grid \(\mathcal A_k\) when the hole \(\overline{D(c_j,r_j)}\) is created.
In particular, $c_j\in\mathcal A_{\kappa(j)}$.

By construction,
\[
 \bigcup_{k\ge1}\mathcal A_k\subset\bigcup_{j\ge1}D(c_j,r_j).
\]
Note that the right hand side is dense in $Q$ as the left hand side is dense in $Q$ and the right hand side consists of infinitely many disjoint discs.
Set
\[
 E=\overline{D(0,1)}\setminus\bigcup_{j\ge1}D(c_j,r_j).
\]
Then the set $E$ is compact, contains $0$ and $\bigcup_{j\ge1} b D(c_j,r_j)$. 
Moreover, $E\cap Q$ has empty interior.

\paragraph{Smooth potential functions.}
Let $\beta_j\in C^\infty(\C)$ be radial about $c_j$, have integral
one, be positive on $D(c_j,r_j)$, and vanish to infinite order at its
boundary and outside $\overline{D(c_j,r_j)}$. For example, one may let $\beta_j$ be some constant multiple of
$\exp[-\frac{1}{r_j^2-|z-c_j|^2}]$ inside $D(c_j,r_j)$. 
Let
\[
 \phi_j(z)=\frac{1}{2\pi}\int_\C\beta_j(w)\log|z-w|\,\dd A(w).
\]
\begin{lemma}\label{lem:hole-potential}
$\phi_j$ is a smooth function on $\C$ satisfying 
$\Delta\phi_j=\beta_j$, and $ \phi_j(z)=\frac{1}{2\pi}\log|z-c_j| $
for $|z-c_j|\ge r_j.$
\end{lemma}
\begin{proof}
Write $\beta_j(w)=\tilde{\beta}_j(|w-c_j|)$. Since $\beta_j$ has total integral one, $$ 2\pi\int_0^{r_j}\tilde{\beta}_j(s)s\dd s=1.$$
Fix $z$ with $|z-c_j|>r_j$. 
Applying the
mean value property to the harmonic function $\log|z-w|$, 
\[
 \frac{1}{2\pi}\int_0^{2\pi}
 \log|z-c_j-se^{i\theta}|\dd\theta
 =\log|z-c_j|,
\]
for $0\le s\le r_j$. 
Using polar coordinates centered at $c_j$, we therefore obtain
\begin{align*}
 \phi_j(z)
 &=\frac{1}{2\pi}\int_0^{r_j}\tilde{\beta}_j(s)s
   \left(\int_0^{2\pi}\log|z-c_j-se^{i\theta}|\dd\theta\right)\dd s\\
 &=\log|z-c_j|\int_0^{r_j}\tilde{\beta}_j(s)s\dd s
 =\frac{1}{2\pi}\log|z-c_j|.
\end{align*}
The formula for $|z-c_j|=r_j$ follows by continuity.
\end{proof}

Let $ L_j=\bigl(m_{\kappa(j)}^2B_{\kappa(j)}\bigr)^2$. 
Starting with $d_0=1$, choose $d_j$ inductively to be the least
positive multiple of $d_{j-1}$ satisfying the following conditions:
\begin{itemize}[leftmargin=*,itemsep=3pt,topsep=4pt]
\item $\displaystyle
 \frac{L_j}{d_j}
 \le2^{-j}\min_{0\le n<j}\frac{2^{-n-4}}{d_n}$;
\item $\displaystyle
 \frac{4\pi}{d_j}\left(\|\phi_j\|_{C^j(\overline{D(0,j)})}
          +\|\beta_j\|_{C^j(\overline{D(0,j)})}\right)
 \le2^{-j}$.
\end{itemize}

We have the following direct consequences. 

\begin{corollary}\label{cor:log-tail}
For every $n\ge0$,
\begin{equation}\notag
 d_n\sum_{j>n}\frac{L_j}{d_j}\le2^{-n-4}.
\end{equation}
In particular, both $\sum_j\frac{L_j}{d_j}$ and $\sum_j\frac{1}{d_j}$ converge.
\end{corollary}

\begin{corollary}\label{cor:smooth-potential}
The series
\[
 \phi=\sum_{j\ge1}\frac{4\pi}{d_j}\phi_j,
 \quad \Delta\phi=\sum_{j\ge1}\frac{4\pi}{d_j}\beta_j
\]
converge absolutely in every $C^r$ norm on every compact subset of $\C$.
As a consequence, $\phi$ is a smooth subharmonic function and
$\Delta\phi =0$ on $E$.
Moreover, for any $z \in E$, 
\begin{equation}\label{eq:point-potential}
 \phi(z)=2\sum_{j\ge1}\frac{\log|z-c_j|}{d_j}, 
\quad
 \phi(0)=2\sum_{j\ge1}\frac{\log|c_j|}{d_j}.
\end{equation}
\end{corollary}

\paragraph{Hartogs domain.} We construct a Hartogs domain as follows.

\begin{proposition}\label{prop:domain}
Let 
$$ r_0(z,w)=e^{\phi(z)}|w|^2+\psi(|z|^2)-1, 
$$ where
\[
 \psi(s)=
 \begin{cases}
 0,&s\le1,\\[2pt]
 \displaystyle\int_1^s e^{-\frac{1}{\tau-1}}\,\dd\tau,&s>1. 
 \end{cases}
\]
Then $\Omega_0=\{r_0<0\}\subset\C^2$ is a bounded pseudoconvex Hartogs domain with smooth boundary and $r_0$ is a plurisubharmonic
 defining function.  The weakly pseudoconvex
boundary locus of $\Omega_0$ is
\begin{equation}\label{eq:weak-locus}
 W=\{(z,e^{-\frac{\phi(z)}{2}}e^{it}):z\in E,\ t\in\R/2\pi\Z\}.
\end{equation}
\end{proposition}

\begin{proof}
Note that $\psi$ is smooth, nondecreasing, convex, and tends to
infinity.  Then $A_0:=\{z:\psi(|z|^2)<1\}$ is a bounded disc in $\mathbb{C}$.  For any fixed $z \in A_0$,  each
fiber  is a disc of radius $(1-\psi(|z|^2))^{\frac{1}{2}} e^{-\frac{1}{2}\phi(z)}$ centered at zero.
This shows that $\Omega_0$ is a bounded Hartogs domain.

  On the boundary,
$(r_0)_w\ne0$ when $w\ne0$.  If $w=0$, then $\psi(|z|^2)=1$, so
$z\ne0$ and $\psi'(|z|^2)>0$, yielding $(r_0)_z\ne0$. This shows that $r_0$ is a defining function. 
For $\xi=(\xi_z,\xi_w)$, it follows from the direct differentiation that 
\[
 H_{e^\phi|w|^2}(\xi)
 =e^\phi|\xi_w+w\phi_z\xi_z|^2
   +e^\phi|w|^2\phi_{z\bar z}|\xi_z|^2
\]
and
$$H_{\psi(|z|^2)}(\xi)=(\psi'(|z|^2)+|z|^2\psi''(|z|^2))|\xi_z|^2$$
and thus $r_0$ is plurisubharmonic. 

We now identify the weakly pseudoconvex boundary locus.
Suppose first that $Z=(z,w)\in b\Omega_0$ and $|z|\le1$.
Then $\psi, \psi', \psi''$ vanish at $|z|^2$, and
the boundary equation reduces to $e^{\phi(z)}|w|^2=1$, so $w\ne0$.
A vector $\xi=(\xi_z,\xi_w)$ is complex tangential at $Z$ exactly when
\[
 0=(r_0)_z\xi_z+(r_0)_w\xi_w
  =e^\phi\bar w\bigl(w\phi_z\xi_z+\xi_w\bigr),
\]
or equivalently, $\xi_w=-w\phi_z\xi_z$.
It follows that 
\[
 H_{r_0}(Z;\xi)
 =e^\phi|w|^2\phi_{z\bar z}|\xi_z|^2
 =\frac{1}{4}\Delta\phi(z)|\xi_z|^2.
\]
A nonzero complex tangent vector must have $\xi_z\ne0$.
Thus $Z$ is weakly pseudoconvex exactly when $\Delta\phi(z)=0$.
It follows from Corollary \ref{cor:smooth-potential} that
the zero set of $\Delta\phi$ in $\overline{D(0,1)}$ is exactly $E$.
If $|z|>1$, then $ \psi'(|z|^2)+|z|^2\psi''(|z|^2)>0.$ It follows that $r_0$ is strictly plurisubharmonic for $|z|>1$. 
Therefore, the weakly pseudoconvex boundary locus is exactly the set
in \eqref{eq:weak-locus}.
\end{proof}

\subsection{Logarithm coordinates and the compact set}
\label{sec:coding}

\paragraph{Logarithm values as coordinates.}
For each fixed $z\in E$, let $u=(u_{c_j})_{j\ge1}$ range over all
sequences of complex numbers satisfying
$$ e^{u_{c_j}}=-\frac{z-c_j}{c_j}.$$
Each entry $u_{c_j}$ is one chosen logarithm value and adding
$2\pi i n_j$ to it, with $n_j\in\Z$, yields another possible choice. It follows that $(z,u)\in E\times\C^{\mathbb N}$, equipped
with the product topology. Now different sequences over the same $z$
represent different parameter points. For example, over $z=0$ the
possible sequences are $(2\pi i n_j)_{j\ge1}$ with
$(n_j)_{j\ge1}\in\Z^{\mathbb N}$. 

\paragraph{Logarithms at grid points.}
Fix a grid point $a$, and let $j=j(a)$, the index of the corresponding 
hole with center $c_j$. For $z\in E$,  $ \left|\frac{c_j-a}{z-c_j}\right|
 \le\frac{|c_j-a|}{r_j}<1.$ Also, since \(\overline{D(c_j,r_j)}\subset Q\setminus\{0\}\), $\frac{|c_j-a|}{|c_j|} < \frac{|c_j-a|}{r_j}<1$. 
 Throughout the paper, $\operatorname{Log}$ denotes the principal branch
of the logarithm function on $\C\setminus(-\infty,0]$.
giving by the Taylor series
$ \operatorname{Log}(1+\zeta)
 =\sum_{n=1}^{\infty}\frac{(-1)^{n+1}}{n}\zeta^n,$ 
for $ |\zeta|<1,$
 define
\begin{equation}\label{eq:sample-parameter-log}
 u_a(z,u)=u_{c_j}+
 \operatorname{Log}\left(1+\frac{c_j-a}{z-c_j}\right)
 -\operatorname{Log}\left(1-\frac{c_j-a}{c_j}\right).
\end{equation}
Obviously, the choice
of logarithm value of $u_a(z,u)$ is inherited from $u_{c_j}$, and
\[
 e^{u_a(z,u)}
 =\left(-\frac{z-c_j}{c_j}\right)
   \frac{z-a}{z-c_j}\frac{c_j}{a}
 =-\frac{z-a}{a}.
\]
When $a=c_j$, $u_a(z,u)=u_{c_j}$.
At $(z,u)=(0,(0)_j)$, 
$u_a$ vanishes for every $a$. The value 
$u_a(z,u)$ depends on $z$ as well as the chosen
logarithm coordinate $u_{c_j}$ and
 each $u_a(z,u)$ is a
single complex number once $(z,u)$ is fixed. 

\paragraph{Moment conditions and compactness.}
Define the logarithmic moment of the $k$th grid by
\[
 s_k(z,u)=\frac{1}{m_k^2}\sum_{a\in\mathcal A_k}|u_a(z,u)|^{\frac{1}{2}}, 
\]
which is a single-valued continuous function of the pair $(z,u)$. 
The \emph{moment conditions} $s_k(z,u)\le B_k =2^{k+8}$ 
inspire the following definition: 
\begin{equation}\label{eq:blockwise-moments}
 \mathcal K=\left\{(z,u)\in E\times\C^{\mathbb N}:
 |z|\le\frac{1}{4},\;
 e^{u_{c_j}}=-\frac{z-c_j}{c_j}\ \text{for all }j\ge1,\;
 s_k(z,u)\le B_k\ \text{for all }k\ge1
 \right\}.
\end{equation}

\begin{lemma}\label{lem:parameter-set}
 $\mathcal K$ is a nonempty  compact subset of $E\times\C^{\mathbb N}$ in the product topology satisfying 
 $|u_{c_j}|\le L_j$ for all $j$.
\end{lemma}
\begin{proof}
The pair $(0,(0)_j)$ belongs to $\mathcal K$, because every $u_a$
vanishes there. Thus $\mathcal K \not= \emptyset$. Since
$c_j\in\mathcal A_{\kappa(j)}$ and \(u_a=u_{c_j}\) when \(a=c_j\),
it follows that 
\[
s_{\kappa(j)}=\frac{1}{m_{\kappa(j)}^2}\sum_{a\in\mathcal A_{\kappa(j)}}|u_a|^{\frac{1}{2}}
\ge \frac{|u_{c_j}|^{\frac{1}{2}}}{m_{\kappa(j)}^2}, 
\]
yielding 
 $|u_{c_j}|\le \left(B_{\kappa(j)} m_{\kappa(j)}^2\right)^2=L_j$. Consequently $\mathcal K$ is compact as $\mathcal K$ is a closed
subset of product of compact sets
$ \left(E\cap\overline{D(0,\frac{1}{4})}\right)
       \times\prod_{j\ge1}\overline{D(0,L_j)}.$
\end{proof}

Let
$$ \mathcal C(z,u)=
 \left(z,e^{-\frac{\phi(0)}{2}}\exp\left[-\sum_{j\ge1}\frac{u_{c_j}}{d_j}\right]\right)$$
 and define 
$$ K=\mathcal C(\mathcal K).$$
Set $p_\#=(0,e^{-\frac{\phi(0)}{2}})$.

\begin{proposition}\label{prop:K-boundary}
The set $K$ is a nonempty compact subset of $W$.
\end{proposition}

\begin{proof}
Since $(0,(0)_j)\in \mathcal K$,  $\mathcal C(0,(0)_j)=p_\#\in K$. 
It follows from  Lemma \ref{cor:log-tail} and Lemma~\ref{lem:parameter-set} that $\mathcal C$ is a well defined
 continuous map since 
\[
 \sum_{j\ge1}\frac{|u_{c_j}|}{d_j}
 \le\sum_{j\ge1}\frac{L_j}{d_j}<\infty
 \quad\hbox{on }\mathcal K.
\]
Since $\mathcal K$ is compact, $K$ is also compact.

For $(z,w)=\mathcal C(z,u)\in K$, by 
$\Rea u_{c_j}=\log|z-c_j|-\log|c_j|$, 
\eqref{eq:point-potential} implies
\[
 |w|=e^{-\frac{\phi(0)}{2}}
       \exp\left[-\sum_{j\ge1}\frac{\Rea u_{c_j}}{d_j}\right]
     =e^{-\frac{\phi(z)}{2}}.
\]
Since $z\in E\cap\overline{D(0,\frac{1}{4})}$, this proves
$K\subset W\subset b\Omega_0$ by \eqref{eq:weak-locus}.
\end{proof}

\paragraph{Polynomial convexity.}
To prove that $K$ is polynomially convex, we construct holomorphic
functions recovering the logarithm coordinates.
 For $(z,w)\in\C^2$, define polynomial functions inductively by 
\[
 P_0=e^{\frac{\phi(0)}{2}}w,\quad
 P_n=(e^{\frac{\phi(0)}{2}}w)^{d_n}
       \prod_{j\le n}\left[-\frac{z-c_j}{c_j}\right]^{\frac{d_n}{d_j}}
\]     for  all $n\ge1$.
For $n\ge0$, let
\[
 \widetilde{\mathcal V}_n
 =\bigcap_{\nu=0}^{n}\{(z,w)\in\C^2:|P_\nu(z,w)-1|<\frac{1}{4}\}.
\]
These open sets satisfy
$\widetilde{\mathcal V}_{n+1}\subset\widetilde{\mathcal V}_n$.
With $d_0=1$, define
$\ell_n:\widetilde{\mathcal V}_n\to\C$ and
$U_{c_j}:\widetilde{\mathcal V}_j\to\C$ by
\[
 \ell_n=d_n^{-1}\operatorname{Log}P_n,\quad
 U_{c_j}=d_j(\ell_j-\ell_{j-1})\quad ~{\rm for~}j\ge1.
\]
For a grid point $a$, let $j=j(a)$ and define $U_a$ on the open set
\[
 \mathcal V_a=\widetilde{\mathcal V}_j\cap
 \{(z,w)\in\C^2:|z-c_j|>|a-c_j|\}
\]
by
\begin{equation}\label{eq:sample-decoder}
 U_a=U_{c_j}+
 \operatorname{Log}\left(1+\frac{c_j-a}{z-c_j}\right)
 -\operatorname{Log}\left(1-\frac{c_j-a}{c_j}\right).
\end{equation}
It is easy to verify that all open sets  $\widetilde{\mathcal V}_n,  \mathcal V_a$ contain $p_{\#}$. 

Let \[
 \widehat K=\{Z\in\C^2:|p(Z)|\le\sup_K|p|
 \text{ for every polynomial }p\in\C[z,w]\}
\]
be the polynomially convex hull of $K$. 
 
\begin{lemma}\label{lem:logarithm-decoders}
 $U_a$ and $U_{c_j}$ satisfy the following properties:
\begin{itemize}[leftmargin=*,itemsep=3pt,topsep=4pt]
\item Each $U_a$ is holomorphic on $\mathcal V_a$, and each $U_{c_j}$ is
holomorphic on $\widetilde{\mathcal V}_j$ for $j\ge1$ satisfying 
\begin{equation}\label{alice}
 U_a\circ\mathcal C=u_a,\quad
 U_{c_j}\circ\mathcal C=u_{c_j}\quad\hbox{on }\mathcal K.
\end{equation}

\item Each $U_{c_j}$can be uniformly approximated on $\widehat K$ by polynomials. 

\item $ \widehat K\subset\widetilde{\mathcal V}_n,  \widehat K\subset\mathcal V_a$ 
for every $n\ge0$ and grid point $a$.
\end{itemize}
\end{lemma}

\begin{proof}
At \((z,w)=\mathcal C(z,u)\),
\[
e^{\frac{\phi(0)}{2}}w
=\exp\left[-\sum_{j\ge1}\frac{u_{c_j}}{d_j}\right],
\quad
-\frac{z-c_j}{c_j}=e^{u_{c_j}}.
\]
Since \(d_j\mid d_n\) for \(j\le n\), it follows that
\begin{equation}\label{al1}
\begin{aligned}
P_n\circ\mathcal C
=\exp\left[-d_n\sum_{j\ge1}\frac{u_{c_j}}{d_j}\right]
  \prod_{j=1}^{n}\exp\left[\frac{d_n}{d_j}u_{c_j}\right] 
=\exp\left[
-d_n\sum_{j\ge1}\frac{u_{c_j}}{d_j}
+d_n\sum_{j=1}^{n}\frac{u_{c_j}}{d_j}
\right]
=\exp\left[-d_n\sum_{j>n}\frac{u_{c_j}}{d_j}\right].
\end{aligned}
\end{equation}
For \(n=0\), the same identity follows directly. 
On \(\mathcal K\), it follows from Corollary \ref{cor:log-tail} and Lemma \ref{lem:parameter-set} that 
\begin{equation}\label{al2}
\left| d_n\sum_{j>n}\frac{u_{c_j}}{d_j} \right|
\le d_n\sum_{j>n}\frac{L_j}{d_j}
\le2^{-n-4}.
\end{equation}
Thus \(\left|\operatorname{Im} \left( d_n\sum_{j>n}\frac{u_{c_j}}{d_j}  \right)\right|<\pi\), so 
\[
\ell_n\circ\mathcal C
=\frac{1}{d_n}\operatorname{Log}(P_n\circ\mathcal C)=\frac{1}{d_n}\operatorname{Log}\left(\exp\left[-d_n\sum_{j>n}\frac{u_{c_j}}{d_j}\right]\right)
=-\sum_{i>n}\frac{u_{c_i}}{d_i}.
\]
It follows that \[
\begin{aligned}
U_{c_j}\circ\mathcal C
=d_j\left(
-\sum_{i>j}\frac{u_{c_i}}{d_i}
+\sum_{i\ge j}\frac{u_{c_i}}{d_i}
\right)=d_j\frac{u_{c_j}}{d_j}
=u_{c_j}.
\end{aligned}
\]

By (\ref{al1}) and (\ref{al2}),  for all $n \geq 0$,  
 \begin{equation}\label{al3}
 \|  P_n-1\|_K\le e^{2^{-n-4}}-1 \leq e^{\frac{1}{16}}-1<\frac{1}{4}.   
 \end{equation}
 Since each $P_\nu-1$ is a polynomial, the same bound holds on
$\widehat K$. By applying these bounds for $\nu=0,\ldots,n$, we have 
$\widehat K\subset\widetilde{\mathcal V}_n$.
Also all $\ell_n$ and $U_{c_j}$ are defined on open neighborhoods
of $\widehat K$.
 
 Since \(|P_n-1|<\frac{1}{4}\) on \(\widehat K\),
\[
\ell_n=\frac{1}{d_n}\operatorname{Log}P_n
=\frac{1}{d_n}\sum_{\nu=1}^{\infty}
\frac{(-1)^{\nu+1}}{\nu}(P_n-1)^{\nu}.
\]
Each partial sum
\[
S_{n,N}
=\frac{1}{d_n}\sum_{\nu=1}^{N}
\frac{(-1)^{\nu+1}}{\nu}(P_n-1)^{\nu}
\]
is a polynomial in \((z,w)\), because \(P_n\) is polynomial. Moreover,
\[
\|\ell_n-S_{n,N}\|_{\widehat K}
\le\frac{1}{d_n}\sum_{\nu>N}\frac{(\frac{1}{4})^{\nu}}{\nu}
\rightarrow0.
\]
Therefore \(\ell_n\)can be uniformly approximated by polynomials and 
 the polynomials \(d_j(S_{j,N}-S_{j-1,N})\) converge uniformly to \(U_{c_j}=d_j(\ell_j-\ell_{j-1})\) on \(\widehat K\), and thus also on \(K\).
 
By the polynomial identity $ P_j=-P_{j-1}^{\frac{d_j}{d_{j-1}}}\frac{z-c_j}{c_j}$, we have 
\begin{equation}\label{eq:decoded-center-log}
 e^{U_{c_j}}=-\frac{z-c_j}{c_j}
\end{equation}
near $\widehat K$, 
implying that $z\ne c_j$ on $\widehat K$. 
Using $\frac{1}{z-c_j}=-\frac{e^{-U_{c_j}}}{c_j}$,  $\frac{1}{z-c_j}$
can also be uniformly approximated  on \(\widehat K\) by polynomials. Consequently, 
\[
\sup_{\widehat K}\left|\frac{1}{z-c_j}\right|
\le\sup_K\left|\frac{1}{z-c_j}\right|
\le\frac{1}{r_j}
\]
as the projection of $K$ to the base is contained in $E$. 
Hence \(|z-c_j|\ge r_j\) on \(\widehat K\). Since \(a\) lies inside the \(j\)th hole,
\[
|z-c_j|\ge r_j>|a-c_j|
\quad\text{on }\widehat K.
\]
Combining this with \(\widehat K\subset\widetilde{\mathcal V}_j\) yields $\widehat K\subset\mathcal V_a.$ Thus  $$U_a\circ\mathcal C=u_a$$ follows from (\ref{eq:sample-decoder}).
\end{proof}

\begin{corollary}\label{cor:K-polynomially-convex}
The set $K$ is polynomially convex.
\end{corollary}
\begin{proof}
For each fixed $k$, it follows from Lemma~\ref{lem:logarithm-decoders} that 
all the functions $U_a$,
$a\in\mathcal A_k$, are holomorphic on some open neighborhood $V_k$ of $\widehat K$. On $V_k$,
\[
 \sigma_k(Z)=\frac{1}{m_k^2}\sum_{a\in\mathcal A_k}|U_a(Z)|^{\frac{1}{2}}
\]
 is a continuous plurisubharmonic function. 
 For \(Z=\mathcal C(z,u)\in K\), (\ref{alice}) implies
\begin{equation}\label{alice1}
\sigma_k(Z)
=\frac{1}{m_k^2}\sum_{a\in\mathcal A_k}|U_a(Z)|^{\frac{1}{2}}
=s_k(z,u)\le B_k.
\end{equation}
It follows from \cite[Corollary~5.3.5, p.~199]{Klimek} that
$\sigma_k\le B_k$ on $\widehat K$, for every $k$.
For \(Z=(z, w)\in\widehat K\), we know that $ |z|\le\sup_K|z|\le\frac{1}{4}$ and \(z\) lies outside every open hole $D(c_j, r_j)$ from the proof of Lemma \ref{lem:logarithm-decoders}. 
Since $E=\overline{D(0,1)}\setminus\bigcup_jD(c_j,r_j),$
it follows that  $z\in E\cap\overline{D(0,\frac{1}{4})}.$
Set $u^Z=(U_{c_j}(Z))_{j\ge1}.$
It follows from (\ref{eq:decoded-center-log}) that
\[
e^{u^Z_{c_j}}=-\frac{z-c_j}{c_j}.
\]
Moreover, 
$$
u_a(z,u^Z)=u^Z_{c_j}+
\operatorname{Log}\!\left(1+\frac{c_j-a}{z-c_j}\right)
-\operatorname{Log}\!\left(1-\frac{c_j-a}{c_j}\right)
$$
and 
$$U_a(Z)=U_{c_j}(Z)+\operatorname{Log}\!\left(1+\frac{c_j-a}{z-c_j}\right)
-\operatorname{Log}\!\left(1-\frac{c_j-a}{c_j}\right),
$$
yields
 \[
u_a(z,u^Z)=U_a(Z).
\]
Consequently,
\[
s_k(z,u^Z)
=\frac{1}{m_k^2}\sum_{a\in\mathcal A_k}|u_a(z,u^Z)|^{\frac{1}{2}}
=\frac{1}{m_k^2}\sum_{a\in\mathcal A_k}|U_a(Z)|^{\frac{1}{2}}
=\sigma_k(Z)\le B_k.
\]
by (\ref{alice1}). 
 Thus  $(z,u^Z)\in\mathcal K$ for every $Z=(z,w)\in \widehat K$.

On the other hand, by definition,
   \[
   \sum_{j=1}^{N}\frac{U_{c_j}}{d_j}
   =\sum_{j=1}^{N}(\ell_j-\ell_{j-1})
   =\ell_N-\ell_0.
   \]
 Therefore, since \(d_N\ge1\), (\ref{al3}) implies 
\[
\|\ell_N\|_{\widehat K} \leq \| \operatorname{Log} P_N \|_{\widehat K}
\le 2\|P_N-1\|_{\widehat K} \le 2\|P_N-1\|_{K}
\rightarrow0.
\]  
It follows that 
    \[
   \sum_{j\ge1}\frac{U_{c_j}}{d_j}=-\ell_0.
   \]
and thus 
   \[
   \mathcal C(z,u^Z)
   =\left(z,e^{-\frac{\phi(0)}{2}}
      \exp\left[-\sum_{j\ge1}\frac{U_{c_j}(Z)}{d_j}\right]\right) = \left(z,e^{-\frac{\phi(0)}{2}} e^{\ell_0} \right)
   =(z,w)=Z.
   \]
Because \((z,u^Z)\in\mathcal K\), we have $ Z \in K$ for any $Z \in \widehat K$.
We now reach $\widehat K=K$.
\end{proof}

\subsection{The final domain in $\mathbb{C}^2$}
\label{sec:boundary-realization}

Recall that $\Omega_0=\{r_0<0\}$ is a bounded pseudoconvex domain in $\mathbb{C}^2$ with smooth boundary and $K$ is a compact
polynomially convex set contained in the weakly pseudoconvex locus of $b\Omega_0$.
By a classical result attributed to Catlin~\cite{CatlinThesis}
(see Sibony~\cite[Lemma~4, p.~238]{Sibony} and
Stout~\cite[Theorem~1.3.8, p.~25]{Stout}; cf. also the construction in
Forstneri\v{c}~\cite[proof of Theorem~1, p.~299]{Forstneric}), every polynomially convex
compact set $F\subset\C^N$ is the zero set of a nonnegative
$C^\infty$ plurisubharmonic function on $\C^N$ which is strictly
plurisubharmonic on $\C^N\setminus F$.
Choose a nonnegative smooth plurisubharmonic 
function $\rho$ in $\mathbb{C}^2$ such that 
$K=\rho^{-1}(0)$ and $\rho$ is strictly
plurisubharmonic on $\C^2 \setminus K$.
Let $\Phi=\rho^2$.
Since $\rho\ge0$ and $\rho=0$ on $K$, every point of $K$ is a
minimum point and satisfies $\dd\rho=0$. It follows from the direct calculation that
\begin{equation}\label{eq:separator-second-order}
 \Phi=0,\quad \dd\Phi=0,\quad D^2\Phi=0\quad\hbox{on }K,
\end{equation}
where $D^2$ denotes the real Hessian. 
Consequently $\Phi$ is nonnegative and  plurisubharmonic,
vanishes exactly on $K$, and is strictly plurisubharmonic outside $K$.

We now apply a standard plurisubharmonic perturbation argument to realize
$K$ as the entire weakly pseudoconvex boundary locus, while preserving
the defining function and its derivatives up to order two on $K$
(cf. Forstneri\v{c}~\cite[proofs of Theorems~1 and~3, pp.~299, 302]{Forstneric}).
For $\varepsilon>0$, define $ r_\varepsilon=r_0+\varepsilon\Phi$ on  $\C^2$
and \[
 \Omega_\varepsilon=\{Z\in\C^2:r_\varepsilon(Z)<0\}.
\]

\begin{proposition}\label{prop:boundary-realization}
For all sufficiently small $\varepsilon>0$, 
$\Omega_\varepsilon$ is a bounded pseudoconvex domain with
smooth boundary satisfying
\begin{itemize}
\item $r_\varepsilon$ is a plurisubharmonic defining
function of $\Omega_\varepsilon$.
\item The 
weakly pseudoconvex locus of $b\Omega_\varepsilon$ is exactly $K$. 
\item At every point $Z=(z,w)\in K$, the Levi null space  of $b\Omega_\varepsilon$ is  spanned by $(1,-w\phi_z(z))$.
\end{itemize}
\end{proposition}

\begin{proof}
Since $\Phi\ge0$, we have $\Omega_\varepsilon\subset\Omega_0$,
so $\Omega_\varepsilon$ is bounded. Consider $ C=\{r_0\le-\frac{1}{2}\}, A=\{-\frac{1}{2}\le r_0\le0\}.$
For sufficiently small $\varepsilon$, $r_\varepsilon<0$ on $C$.
If \(w\ne0\), then $(r_0)_w=e^{\phi(z)}\overline w\ne0.$
If \(w=0\), the condition \(r_0\ge-\frac{1}{2}\) implies
\(\psi(|z|^2)\ge\frac{1}{2}\). Hence \(|z|^2>1\), where \(\psi'>0\), and $(r_0)_z=\psi'(|z|^2)\overline z\ne0.$
It follows from compactness of \(A\) that $c=\min_A|\nabla r_0|>0.$
Therefore for small $\varepsilon$,
$ |\nabla r_\varepsilon|
 \ge c-\varepsilon\|\nabla\Phi\|_{L^\infty(A)}>\frac{c}{2}$
on $A.$
Since $b\Omega_\varepsilon\subset A$, $r_\varepsilon$ is a smooth defining function of $\Omega_\varepsilon$. 
For sufficiently small $\varepsilon>0$, $\Omega_\varepsilon$
is a small smooth deformation of $\Omega_0$ and thus $\Omega_\varepsilon$ is connected.
Therefore, $\Omega_\varepsilon$ is a bounded smooth pseudoconvex domain with a plurisubharmonic defining
function $r_\varepsilon$. 

Moreover, it follows from \eqref{eq:separator-second-order} that $r_\varepsilon$ and $r_0$, together with all their derivatives
up to order two, agree at every point of $K$. This implies that $K \subset b \Omega_\varepsilon$. Furthermore, $\Omega_0, \Omega_\varepsilon$ have the same 
complex tangent vector on $K$ and Levi forms of $r_0, r_\varepsilon$ on the complex tangent vector agree on $K$. 
Since $K\subset W$, every point of $K$ remains weakly
pseudoconvex for $b \Omega_\varepsilon$.
 Away from $K$, $r_\varepsilon$ has positive definite 
Levi form. 
The weakly pseudoconvex locus on $b\Omega_\varepsilon$ is therefore exactly $K$. Moreover, 
at every point $Z=(z,w)\in K$, the Levi null space  of $b\Omega_\varepsilon$ concides with the complex tangent space, which is  spanned by $(1,-w\phi_z(z))$.
\end{proof}

Fix henceforth one sufficiently small $\varepsilon>0$ as in
Proposition~\ref{prop:boundary-realization}, and write
$\Omega=\Omega_\varepsilon$.

\section{The boundary properties}\label{sec:separation}

\subsection{Failure of property \texorpdfstring{$\Pone$}{P1}}
\label{sec:failure}

For $m\ge1$, let $ J_m=\#\{j:\kappa(j)\le m\}$ 
be the number of actual holes created by the end of block $m$.
Thus every grid point in the first $m$ blocks lies in one of the closed
discs $\overline{D(c_j,r_j)}$, $1\le j\le J_m$, and $\kappa(j)\le m$
for $j\le J_m$. In particular, $j(a)\le J_m$ whenever
$a\in\mathcal A_1\cup\cdots\cup\mathcal A_m$.
Since the construction produces infinitely many holes, $J_m\to\infty$ as $m \to \infty$.
For each $m\ge1$, define 
\[
 \mathcal X_m=\left\{(z,u_{c_1},\ldots,u_{c_{J_m}}):
 z\in\C\setminus\{c_1,\ldots,c_{J_m}\},\quad
 e^{u_{c_j}}=-\frac{z-c_j}{c_j}\ {\rm~ for ~}1\le j\le J_m \right\}, 
\]
with the subspace topology inherited
from $\C^{J_m+1}$.
$ \mathcal X_m$ is a (possibly disconnected) Riemann surface, and the projection from $(z,u_{c_1},\ldots,u_{c_{J_m}})$ to $z$
is locally biholomorphic. The distinguished point is
$o_m=(0,0,\ldots,0)$.

Define the open subset of $\mathcal X_m$ by $ \mathcal V_m= \bigcap_{a\in \cup_{k=1}^m\mathcal A_k} \left\{q\in\mathcal X_m: |z(q)-c_{j(a)}|>|a-c_{j(a)}|\right\}.$ 
For each $a\in\cup_{k=1}^m\mathcal A_k$, let $j=j(a)$, so that
$j\le J_m$, and define $ u_{a,m}$ on $\mathcal V_m$ by
\[
 u_{a,m}=u_{c_j}
 +\operatorname{Log}\left(1+\frac{c_j-a}{z-c_j}\right)
 -\operatorname{Log}\left(1-\frac{c_j-a}{c_j}\right).
\]
It is easy to verify that every $u_{a,m}$ is
holomorphic on $\mathcal V_m$.
Moreover, $ \bigcap_{1\le j\le J_m} \left\{q\in\mathcal X_m: |z(q)-c_j|\ge r_j \right\}$ is contained in $V_m$
and all $u_{a, m}$ satisfy
\[
 e^{u_{a,m}}=-\frac{z-a}{a},
 \quad u_{a,m}(o_m)=0.
\]
For $k\le m$, let 
\[
 s_{k,m}=\frac{1}{m_k^2}\sum_{a\in\mathcal A_k}|u_{a,m}|^{\frac{1}{2}}.
\]
Let $\mathcal O_m$  be the connected component of $o_m$ in the open set
defined by
\begin{equation}\label{eq:finite-blockwise-domain}
 |z|<\frac{1}{4},\quad |z-c_j|>r_j\quad {\rm ~for~}1\le j\le J_m, \quad
 s_{k,m}<B_k\quad  {\rm ~for~} 1\le k\le m. 
\end{equation}

\begin{lemma}\label{lem:finite-domain}
The closure $\overline{\mathcal O_m}$ is compact in $\mathcal X_m$,
and for $1\le j\le J_m$, 
$ |u_{c_j}|\le L_j $
holds on $\overline{\mathcal O_m}$. 
In particular, at every point of $b\mathcal O_m$, at least one of the
inequalities in \eqref{eq:finite-blockwise-domain} holds with
equality. 
\end{lemma}

\begin{proof}
For $j\le J_m$, we have $\kappa(j)\le m$ and
$c_j\in\mathcal A_{\kappa(j)}$. Then (\ref{eq:finite-blockwise-domain}) implies
\[
 \frac{|u_{c_j}|^{1/2}}{m_{\kappa(j)}^2} = \frac{|u_{c_j, m}|^{1/2}}{m_{\kappa(j)}^2}
 \le s_{{\kappa(j)},m}<B_{\kappa(j)},
\]
and thus $|u_{c_j}|<L_j$ on $\mathcal O_m$.
It follows that \[
\overline{\mathcal O_m}
\subset
\overline{D(0,1/4)}
\times\prod_{j=1}^{J_m}\overline{D(0,L_j)}, 
\]
and thus  $\overline{\mathcal O_m}$ is compact in $\mathcal X_m$. The other conclusion follows trivially. 
\end{proof}

Define the holomorphic map on $\mathcal X_m$: 
\[
 \mathcal F_m(z,u)=
 \left(z,e^{-\frac{\phi(0)}{2}}\exp\left[-\sum_{j=1}^{J_m}\frac{u_{c_j}}{d_j}\right]\right),
 \quad \mathcal F_m(o_m)=p_\#.
\]

\begin{lemma}
\label{lem:finite-images}
For all $m \geq 1$, $C_m=\mathcal F_m(\overline{\mathcal O_m})$ are contained in a fixed
compact subset of $\C^2$ and satisfy
\begin{equation}\label{eq:finite-image-convergence}
 \sup_{Z\in C_m}\dist(Z,K)\rightarrow0 \quad {\rm ~as~} m \to \infty.
\end{equation}
In particular, every open neighborhood of $K$ contains $C_m$ for all
sufficiently large $m$.
\end{lemma}

\begin{proof}
It follows from Corollary \ref{cor:log-tail} with $n=0$ and Lemma \ref{lem:finite-domain} that
\[
 \sum_{j=1}^{J_m}\frac{|u_{c_j}|}{d_j}
 \le\sum_{j\ge1}\frac{L_j}{d_j}\le\frac{1}{16}.
\]
In particular, $|z|\le\frac{1}{4}$ and $|w|\le e^{\frac{1}{16}-\frac{\phi(0)}{2}}$ on $C_m$,
so $C_m$ is contained in a fixed compact set.
Let $m_\nu\to\infty$, and let
$Z_\nu=(z_\nu,w_\nu)\in C_{m_\nu}$
be a sequence converging to $Z=(z,w)$.
For each $\nu$, choose
$q_\nu\in\overline{\mathcal O_{m_\nu}}$
such that $\mathcal F_{m_\nu}(q_\nu)=Z_\nu$.
We shall show that $Z\in K$.

For each fixed $j$, the inequalities
$|z_\nu-c_j|\ge r_j$ hold for all sufficiently large $\nu$, because
$J_{m_\nu}\to\infty$. Thus $z\in E\cap\overline{D(0,\frac{1}{4})}$.
Passing to a diagonal subsequence, still indexed by $\nu$, it follows from
$|u_{c_j}(q_\nu)|\le L_j$ that 
$u_{c_j}(q_\nu)\to v_{c_j}$ for every fixed $j$, satisfying
\[
 e^{v_{c_j}}=-\frac{z-c_j}{c_j},\quad |v_{c_j}|\le L_j.
\]
Write
\[
S_\nu=\sum_{j=1}^{J_{m_\nu}}\frac{u_{c_j}(q_\nu)}{d_j},
\quad
S=\sum_{j\ge1}\frac{v_{c_j}}{d_j}.
\]
Fixing \(N\), we have \(J_{m_\nu}\ge N\) for sufficiently large \(\nu\). Thus as $\nu \to \infty$, 
\[
|S_\nu-S|
\le
\sum_{j=1}^{N}
\frac{|u_{c_j}(q_\nu)-v_{c_j}|}{d_j}
+
2\sum_{j>N}\frac{L_j}{d_j} \to 0, 
\]
by letting $\nu$ approaches $\infty$ first and then $N$ approaches $\infty$ using  Corollary~\ref{cor:log-tail}. It follows that 
\[
w=e^{-\frac{\phi(0)}{2}}
\exp\!\left[-\sum_{j\ge1}\frac{v_{c_j}}{d_j}\right].
\]
Write $v=(v_{c_j})_{j\ge1}$ and, for each fixed grid point $a$,
set $v_a=u_a(z,v)$ by \eqref{eq:sample-parameter-log}. Then
\[
u_{a,m_\nu}(q_\nu)
=u_{c_{j(a)}}(q_\nu)+\operatorname{Log}\!\left(1+\frac{c_{j(a)}-a}{z(q_\nu)-c_{j(a)}}\right)
-\operatorname{Log}\!\left(1-\frac{c_{j(a)}-a}{c_{j(a)}}\right).
\]
As $\nu \to \infty$, $u_{a,m_\nu}(q_\nu)\to v_a$.
For each fixed $k$, the bound $s_{k,m_\nu}(q_\nu)\le B_k$ holds
whenever $m_\nu\ge k$, and hence for all sufficiently large $\nu$.
It follows that 
\[
 s_k(z,v)=\frac{1}{m_k^2}\sum_{a\in\mathcal A_k}|v_a|^{\frac{1}{2}}
        =\lim_{\nu\to\infty}s_{k,m_\nu}(q_\nu)\le B_k.
\]
This verifies all condition in 
\eqref{eq:blockwise-moments} and shows $Z\in K$. 
Thus \eqref{eq:finite-image-convergence} follows and we are done.
\end{proof}

We shall apply the following lemma with $Y=\mathcal O_m$,
$\pi$ equal to the base-coordinate projection restricted to $\mathcal O_m$,
and $u_a=u_{a,m}$.

\begin{lemma}\label{lem:majorant}
Fix $a\in Q\setminus\{0\}$. Let $Y$ be a Riemann surface
equipped with a holomorphic map
$\pi:Y\to D(0,\frac{1}{4})\setminus\{a\}$
and a single-valued holomorphic function $u_a:Y\to\C$ satisfying
\[
 e^{u_a(q)}=-\frac{\pi(q)-a}{a}
\]
for $q\in Y$. 
Define
\begin{equation}\label{eq:cover-M1}
g_a=\sqrt{\log\frac{3}{|a|}}
+\sqrt2\,\Rea\sqrt{\log\frac{3}{|a|}-u_a},
\end{equation}
where the square root $\sqrt{\cdot}$ is the holomorphic branch on the right half-plane
with positive real part. Then $g_a$ is a positive harmonic function on $Y$,
and satisfying $g_a\ge|u_a|^{\frac{1}{2}}$. 
\end{lemma}
\begin{proof}
It follows from the definition of $u_a$ that
\[
 \Rea\!\left(\log\frac{3}{|a|}-u_a(q)\right)
 =\log\frac{3}{|\pi(q)-a|}>0, 
\]
since $ 0<|\pi(q)-a| \le|\pi(q)|+|a| <\frac14+\frac1{\sqrt2}<3.$  It follows that $g_a$ is a positive harmonic function. Moreover,  
 For every complex number $x$ in the right
half-plane, $\Rea\sqrt x\ge\frac{|x|^{\frac{1}{2}}}{\sqrt2}$.
Together with $|x+y|^{\frac{1}{2}}\le|x|^{\frac{1}{2}}+|y|^{\frac{1}{2}}$, this yields
\[
 |u_a|^{\frac{1}{2}}
 \le\sqrt{\log\frac{3}{|a|}}
 +\left|\log\frac{3}{|a|}-u_a\right|^{\frac{1}{2}}
 \le g_a.
\]
\end{proof}

\begin{proposition}\label{prop:notP}
The compact set $K$ does not satisfy property $\Pone$.
\end{proposition}
\begin{proof}
Suppose that $K$ has $\Pone$. By fixing $ M>\frac{512}{29}$,  
there are an open neighborhood $V_M$ of $K$ and a real function
$f_M\in C^2(V_M)$ such that $0\le f_M\le1$ and $H_{f_M}\ge MI$ on $V_M$.
By Lemma~\ref{lem:finite-images}, choose $m$ so large that
$\mathcal F_m(\overline{\mathcal O_m})\subset V_M$.

Apply Lemma~\ref{lem:majorant} with $Y=\mathcal O_m$,
$\pi=z|_{\mathcal O_m}$, and $u_a=u_{a,m}$ for each \(a\in\mathcal A_1\cup\cdots\cup\mathcal A_m\).
Define  $g_{a,m}$ using \eqref{eq:cover-M1} and define
\[
 \mathcal B_m=
 \sum_{j=1}^{J_m}\frac{\log\frac{3}{|z-c_j|}}{\log\frac{3}{r_j}}+
 \sum_{k=1}^m\frac{1}{m_k^2B_k}\sum_{a\in\mathcal A_k}g_{a,m}.
\]
It follows from Lemma \ref{lem:majorant} that \(\mathcal B_m\) is a positive harmonic function on $\mathcal O_m$ and
continuous on $\overline{\mathcal O_m}$.
Let $x_j=\pm \frac{j+\frac12}{m_k}, 0\le j<\frac {m_k}2$.
For the grid point \(a=x+iy\), since each possible \(x\)-coordinate occurs in exactly \(m_k\) grid points,  
\[
\frac1{m_k^2}\sum_{a\in\mathcal A_k}|a|^{-\frac12}
\le
\frac2{m_k}\sum_{j=0}^{\frac {m_k}2-1}x_j^{-\frac12} \le 2\int_0^{\frac12}t^{-\frac12}\,dt
=2\sqrt2,
\]
where the second inequality uses Jensen's inequality for the convex function $\gamma(s)=s^{-\frac12}$.
Using $\left(\log\frac{3}{r}\right)^{\frac{1}{2}}\le\left(\frac{3}{r}\right)^{\frac{1}{2}}$, 
it follows that 
\[
\frac{1}{m_k^2}
\sum_{a\in\mathcal A_k}g_{a,m}(o_m) =  \frac{1}{m_k^2}\sum_{a\in\mathcal A_k}
 (1+\sqrt2)\sqrt{\log\frac{3}{|a|}} \leq  \frac{ (1+\sqrt 2) }{m_k^2} \sum_{a\in\mathcal A_k}  \left(\frac{3}{|a|}\right)^{\frac{1}{2}} \leq 2 (1+\sqrt 2)  \sqrt{6}
<16.
\]
Combining   with (\ref{eq:hole-radius-bound}), we reach 
\[
 \mathcal B_m(o_m)
 \le\sum_{j=1}^{J_m}2^{-j-5}
      +16\sum_{k=1}^{m}\frac{1}{B_k}
 <\frac{1}{32}+\frac{1}{16}=\frac{3}{32}.
\]
At a boundary point where $|z-c_j|=r_j$, $ \mathcal B_m \geq 1$. 
 If $s_{k,m}=B_k$, by Lemma~\ref{lem:majorant}, $$ \mathcal B_m \geq  \frac{1}{m_k^2B_k}\sum_{a\in\mathcal A_k} g_{a,m} \geq  \frac{1}{m_k^2B_k}\sum_{a\in\mathcal A_k} |u_{a, m}|^\frac{1}{2} =\frac{s_{k, m}}{B_k} = 1. $$
 It follows from (\ref{eq:finite-blockwise-domain}) that on $b\mathcal O_m$,
\begin{equation}\label{eq:barrier-boundary}
 |z|^2+\frac{\mathcal B_m}{16}\ge\frac{1}{16}. 
\end{equation}

Set
\[
 q_m=f_M\circ\mathcal F_m-M|z|^2-\frac{M}{16}\mathcal B_m.
\]
Then it is easy to verify that $q_m$ is  continuous on $\overline{\mathcal O_m}$ and
subharmonic in $\mathcal O_m$.

It follows from Lemma \ref{lem:finite-images} and 
\eqref{eq:barrier-boundary} that 
\[
 q_m\le1-M\left(|z|^2+\frac{\mathcal B_m}{16}\right)
      \le1-\frac{M}{16}
\]
on $b \mathcal O_m$. By the maximum principle,  $q_m(o_m) \le1-\frac{M}{16}$. 
Since $\mathcal F_m(o_m)=p_\#$,
$\mathcal B_m(o_m)\le\frac{3}{32}$, and $f_M(p_\#)\ge0$, we obtain
\[
 0\le f_M(p_\#)
 \le1-\frac{M}{16}\bigl(1-\mathcal B_m(o_m)\bigr)
 \le1-\frac{29}{512}M<0.
\]
This proves the proposition.
\end{proof}

\subsection{Compactness}
\label{sec:weights}

Fix $k$. For each $a\in\mathcal A_k$, set $j=j(a)$ and choose
\[
 0<\rho_a<\min\left\{\frac{1}{16m_k},
 \frac{r_j-|a-c_j|}{2}\right\}.
\]
Obviously, we have $\overline{D(a, \rho_a)} \subset D(c_{j(a)}, r_{j(a)})$. 
Let $S_k=S(m_k,B_k,\rho)$ be the domain from
Section~\ref{sec:spectral}, 
and it follows from Proposition \ref{lem:spectral} that 
\begin{equation}\label{eq:blockgap}
 \lambda_1(S_k)>R_k. 
\end{equation}

 \begin{lemma}\label{lem:covering-map} 
 For any $a\in\mathcal A_k$, let $U_a$ be the function defined
by \eqref{eq:sample-decoder}.
 Then $ e^{U_a}=-\frac{z-a}{a}$.  
 For each $k$, 
\[
 \mathcal G_k(z,w)
 =\left(z,(U_a(z,w))_{a\in\mathcal A_k}\right)
\]
is a holomorphic map from an open neighborhood  of $K$ into $S_k$. 
\end{lemma}

\begin{proof}
By Lemma~\ref{lem:logarithm-decoders},   all the functions $U_a$, $a\in\mathcal A_k$,
are holomorphic on a common neighborhood of $K$.
For $j=j(a)$, it follows from \eqref{eq:sample-decoder} that 
\[
 e^{U_a}
 =-\frac{z-c_j}{c_j}
 \frac{1+\frac{c_j-a}{z-c_j}}
      {1-\frac{c_j-a}{c_j}}
 =-\frac{z-a}{a}.
\]
Moreover, 
by \eqref{alice1}, we have
\[
 \frac{1}{m_k^2}\sum_{a\in\mathcal A_k}
 |U_a|^{\frac{1}{2}}
 =\sigma_k\le B_k<2B_k
\]
on $K$. 
Thus, by the definition of $S_k$,
$\mathcal G_k(K)\subset S_k$.
\end{proof}

\begin{lemma}\label{lem:resolvent}
On $S_k$, there is a smooth strictly positive function $h_k$ satisfying
\begin{equation}\label{eq:resolvent}
 (-\Delta-R_k)h_k=1.
\end{equation}
\end{lemma}

\begin{proof}
It follows from the definition that  $S_k$ has finite area. 
By the definition of \(\lambda_1(S_k)\),
\[
\int_{S_k}|u|^2\,\mathrm dA
\le\frac{1}{\lambda_1(S_k)}
\int_{S_k}|\nabla u|^2\,\mathrm dA.
\]
Consequently,
\begin{equation}\label{chu1}
\int_{S_k}|\nabla u|^2\,\mathrm dA
-R_k\int_{S_k}|u|^2\,\mathrm dA
\ge
\left(1-\frac{R_k}{\lambda_1(S_k)}\right)
\int_{S_k}|\nabla u|^2\,\mathrm dA,
\end{equation}
where $1-\frac{R_k}{\lambda_1(S_k)}$ is positive because \(\lambda_1(S_k)>R_k\). By Poincaré inequality, the right hand side is equivalent to the \(H_0^1\)-norm. Thus the existence and uniqueness of the weak solution $h_k \in H_0^1(S_k)$ follow from the Lax-Milgram theorem
\cite[Theorem~5.8]{GT}, and smoothness follows from
\cite[Corollary~8.11]{GT}.

Let $h_k^-:=\max\{-h_k,0\} \in H_0^1(S_k)$. Then
\[  \int_{S_k}|\nabla h_k^-|^2\,\mathrm dA
-R_k\int_{S_k}|h_k^-|^2\,\mathrm dA
=
-\int_{S_k}\nabla h_k \cdot\nabla h_k^- \,\dd A
                   +R_k\int_{S_k} h_k h_k^- \,\dd A 
                   =
-\int_{S_k}h_k^-\,\mathrm dA\le0.
\]
By (\ref{chu1}), \(h_k^-=0\), hence \(h_k\ge0\).
Suppose that $h_k$ vanishes at an
interior point, it would have a local minimum there, whereas
\eqref{eq:resolvent} would yield $\Delta h_k=-1$ at that point.
This is impossible. Therefore $h_k>0$ on every component of $S_k$.
\end{proof}

\begin{proposition}\label{prop:compactness}
The boundary $b\Omega$ satisfies property $\Pt$, and the
$\bar\partial$-Neumann operator $N_1$ on $\Omega$ is compact.
\end{proposition}
\begin{proof}
By Proposition~\ref{prop:boundary-realization}, the weakly pseudoconvex
locus of $b\Omega$ is $K$, and the Levi null space $\mathcal N_Z$
at $Z=(z,w)\in K$ is spanned by
$ T(Z)=(1,-w\phi_z(z))$ with $|T|\ge1$.
Let $C_T=\max_{Z\in K}|T(Z)|^2<\infty$. 
Given $A>0$, choose $k$ with $R_k>4AC_T$.
Let $h_k$ be the positive solution from Lemma~\ref{lem:resolvent}
and set $v_k=-\log(h_k\circ\mathcal G_k)$. Then $v_k$ is defined on some open neighborhood of $K$ and
is locally independent of $w$. 
It follows from the straightforward calculation that 
\eqref{eq:resolvent} implies
\begin{equation}\label{eq:tangentnonlinear}
 \Qf_{v_k}(T)
 =-\frac{(h_k)_{z\bar z}}{h_k}\circ\mathcal G_k
 =\frac{1}{4}\left(R_k+\frac{1}{h_k}\right)\circ\mathcal G_k
\end{equation}
on $K$.
Let $\xi=cT(Z)$ be any nonzero null vector at $Z\in K$. By \eqref{eq:tangentnonlinear}, we have 
\begin{equation}\notag\label{eq:null-Q-bound}
 \Qf_{v_k}(Z;\xi)
 >\frac{R_k}{4}|c|^2
 \ge\frac{R_k}{4C_T}|\xi|^2>A|\xi|^2.
\end{equation}
By the  reduction in \cite{C08} (cf. \cite[p.~115, Remark~(iii) after Lemma~4.28]{S10} as well),  $b\Omega$ satisfies property  $\Pt$.
Thus it follows from McNeal's theorem
\cite{McNeal} that $N_1$ is compact.
\end{proof}

\subsection{The construction of the domain in $\mathbb{C}^2$}\label{sec:completion}

Combining Proposition~\ref{prop:boundary-realization}, Proposition~\ref{prop:notP} and Proposition~\ref{prop:compactness}, we proved Theorem \ref{thm:main} for $n=2$. 

\begin{theorem}\label{2d} 
There exists a bounded pseudoconvex domain
$\Omega\subset\mathbb C^2$ with smooth boundary such that the $\bar\partial$-Neumann operator $N_1$ on $\Omega$ is compact and $b\Omega$ does not satisfy Catlin's property $\Pone$.
\end{theorem}

\section{Examples in higher dimensions}\label{sec:higher-dimensions}

Fix $0< \varepsilon \ll 1$ and
let $r_\varepsilon$ be the definition function of $\Omega=\Omega_\varepsilon$ as in Proposition \ref{prop:boundary-realization}. 
For an integer $n\ge3$, write
$(Z,\zeta)\in\C^2\times\C^{n-2}$ and define  $R_n(Z,\zeta)=r_\varepsilon(Z)+|\zeta|^2$. Now we prove Theorem \ref{thm:main} for $n \geq 3$. 

\begin{theorem}\label{thm:higher-dimensions}
For every integer $n\ge3$, $ \Omega_n=\{(Z,\zeta)\in\C^n:R_n(Z,\zeta)<0\}$ 
has the following properties:
\begin{enumerate}
\item $\Omega_n$ is a bounded pseudoconvex domain with
smooth boundary, and $R_n$ is a globally smooth
plurisubharmonic defining function.

\item The weakly pseudoconvex locus on $b\Omega_n$ is
$K_n=K\times\{0\}$ and the Levi null space  $\mathcal N^{(n)}_{(Z,0)}$ of $b\Omega_n$ at $(Z,0)$ is $\mathcal N_Z\times\{0\}$, where $\mathcal N_Z$ denotes the Levi-null
space of $b\Omega$ at $Z\in K$.

\item $b\Omega_n$ satisfies property $\Pt$ and fails
property $\Pone$ and thus $\bar\partial$-Neumann operator $N_1$ on
$\Omega_n$ is compact.
\end{enumerate}
\end{theorem}

\begin{proof}

It is straightforward to verify that $\Omega_n$ is a bounded pseudoconvex domain with
smooth boundary and $R_n$ is a globally smooth
plurisubharmonic defining function. Moreover,  it follows that $ T^{1,0}_{(Z,0)}b\Omega_n =T^{1,0}_Zb\Omega\times\C^{n-2}, \mathcal N^{(n)}_{(Z,0)}=\mathcal N_Z\times\{0\}
$ and the weakly pseudoconvex locus on $b\Omega_n$ is
$K_n=K\times\{0\}$.

By the proof of Proposition~\ref{prop:compactness}, for every
$A>0$, there exists a real-valued function $f_A\in C^\infty(\C^2)$ such that
\begin{equation}\label{eq:base-null-weights}
 H_{f_A}(Z;v)-|\partial f_A(Z)(v)|^2\ge A|v|^2
\end{equation}
for  $Z\in K, v\in\mathcal N_Z$.
Define $F_A$ on  $\C^n$ by
$F_A(Z,\zeta)=f_A(Z)$. For a null vector
$\xi=(v,0)\in\mathcal N^{(n)}_{(Z,0)}$, it follows from
\eqref{eq:base-null-weights} that 
\begin{equation}\label{eq:higher-null-weights}
 \begin{split}
 H_{F_A}\bigl((Z,0);\xi\bigr)
 -|\partial F_A(Z,0)(\xi)|^2
 =H_{f_A}(Z;v)-|\partial f_A(Z)(v)|^2 \ge A|v|^2=A|\xi|^2.
 \end{split}
\end{equation}
Thus $b\Omega_n$ satisfies $\Pt$ and  $N_1$ is compact on
$\Omega_n$.

It is easy to check that the inclusion $\iota(Z)=(Z,0)$ satisfies
$\iota(b\Omega)\subset b\Omega_n$.  We show that 
 $b\Omega_n$ does not satisfy property $\Pone$ by contradiction. Suppose not. For every $M>0$,
choose a neighborhood $V_M$ of $b\Omega_n$ and a real
$\lambda_M\in C^2(V_M)$ with
$0\le\lambda_M\le1$ and $H_{\lambda_M}\ge MI$.
Then $U_M=\iota^{-1}(V_M)$ is a neighborhood of $b\Omega$,
and $g_M=\lambda_M\circ\iota$ satisfies
\[
 0\le g_M\le1,\quad
 H_{g_M}(Z;v)
 =H_{\lambda_M}\bigl((Z,0);(v,0)\bigr)
 \ge M|v|^2
\]
for $Z\in U_M, v\in\C^2$. 
This is a contradiction to Proposition~\ref{prop:notP}.
Thus $b\Omega_n$ fails property $\Pone$.
\end{proof}

\bigskip

{\bf Acknowledgement.}
The author is grateful to Qianyun Wang and Xu Zhang for their
collaboration on the earlier work \cite{WYZ26}, which provided
some inspiration for the present paper. 
The author was partially supported by Zhejiang
Provincial Natural Science Foundation of China (Grant No. LQKWL26A0201).

\medskip

{\bf AI Statement.}
The three-dimensional example constructed by the author and his
collaborators in \cite{WYZ26} prompted the author to investigate whether
compactness of $N_1$ on a bounded smooth pseudoconvex domain in $\mathbb C^2$
 implies property $(P_1)$ for the boundary.
To address this question, the author devised a strategy combining
potential-theoretic and spectral methods to construct a compact,
polynomially convex set $K\subset\mathbb C^2$ satisfying property
$(\widetilde P_1)$ but failing property $(P_1)$.
The author further imposed the key geometric requirement that $K$
lie in the weakly pseudoconvex boundary locus of an initial 
bounded smooth pseudoconvex domain, allowing a plurisubharmonic perturbation
to make $K$ the entire weakly pseudoconvex boundary locus.

The work was developed through an iterative process of exploration
and refinement under the author's direction. ChatGPT was used as a
supporting tool to help work out technical details of the construction,
refine the proofs, and improve the exposition of the manuscript.
The author takes full responsibility for the mathematical content
of the paper.


\begin{thebibliography}{99}
\bibitem{CatlinThesis}
D. Catlin, Boundary behavior of holomorphic functions on weakly
pseudoconvex domains, Thesis (Ph.D.)–Princeton University. 1978. 93 pp.

\bibitem{C83}
D. Catlin, {\em Global regularity of the $\bar\partial$-Neumann problem}, Complex analysis of several variables (Madison, Wis., 1982), 39–49,
Proc. Sympos. Pure Math., 41, Amer. Math. Soc., Providence, RI, 1984.

\bibitem{C08}
M.  Çelik, Contributions to the compactness theory of the $\bar\partial$-Neumann operator, Thesis (Ph.D.)–Texas A\&M University. 2008. 79 pp. ISBN: 978-0549-72143-7








\bibitem{CS01} S.-C. Chen, M.-C. Shaw, Partial Differential Equations in Several Complex Variables, AMS/IP Studies in Advanced Mathematics, vol. 19, American Mathematical Society/International Press, Providence, RI/Boston, MA, 2001.




\bibitem{ChristFu} M. Christ, S. Fu, {\em Compactness in the $\bar\partial$-Neumann problem, magnetic Schrödinger operators, and the Aharonov-Bohm effect}, Adv. Math. 197 (2005), no. 1, 1–40.




\bibitem{FK72}
G. B. Folland, J. J. Kohn, The Neumann Problem for the Cauchy-Riemann
Complex, Annals of Mathematics Studies 75, Princeton University Press, 1972.



\bibitem{Forstneric}
F. Forstneri\v{c}, {\em Complements of Runge domains and holomorphic hulls},
Michigan Math. J. 41 (1994), no.~2, 297--308.




\bibitem{F26} S. Fu, An introduction to spectral theory of the $\bar\partial$-Neumann Laplacian, lecture notes, to be published.


\bibitem{FQZ21}
S. Fu, C. Qiu, W. Zhu, {\em Spectral stability of the $\bar\partial$-Neumann Laplacian: the Kohn-Nirenberg elliptic regularization}, J. Geom. Anal. 31 (2021), no. 4, 3968–3987. 


\bibitem{FS98} S. Fu, E. J. Straube, {\em Compactness of the $\bar\partial$-Neumann problem on convex domains}, J. Funct. Anal. 159 (1998), no. 2, 629–641.




\bibitem{FS01}
S. Fu, E. J. Straube, {\em Compactness in the  $\bar\partial$-Neumann problem}, Complex analysis and geometry (Columbus, OH, 1999), 141–160, Ohio State Univ. Math. Res. Inst. Publ., 9, de Gruyter, Berlin, 2001.


\bibitem{FS02}
S. Fu, E. J. Straube, {\em Semi-classical analysis of Schr\"odinger operators and compactness in the $\bar\partial$-
Neumann problem}, J. Math. Anal. Appl. 271 (2002), 267–282. Correction in ibid 280
(2003), 195–196.

\bibitem{FZ22}
S. Fu, W. Zhu, {\em Spectral stability of the  $\bar\partial$-Neumann Laplacian: domain perturbations}, J. Geom. Anal. 32 (2022), no. 2, Paper No. 57, 34 pp.


\bibitem{GT}
D. Gilbarg and N. S. Trudinger, Elliptic Partial Differential Equations of Second Order,
second edition, Springer, Berlin, 2001 reprint.







\bibitem{HI97} G. M. Henkin, A. Iordan, {\em Compactness of the Neumann operator for hyperconvex domains with non-smooth $B$-regular boundary}, Math. Ann. 307 (1997), no. 1, 151–168.

\bibitem{H65} L. H\"ormander, {\em $L^2$-estimates and existence theorems for the operator}, Acta Math. 113 (1965), 89-152.



\bibitem{KN65} J. J. Kohn, L. Nirenberg, {\em Non-coercive boundary value problems}, Comm. Pure Appl. Math. 18 (1965), 443–492.




\bibitem{Klimek}
M. Klimek, Pluripotential Theory,
London Mathematical Society Monographs, New Series, vol.~6,
Clarendon Press, Oxford, 1991.

\bibitem{M98} P. Matheos, Failure of compactness for the d-bar Neumann problem for two complex dimensional Hartogs domains with no analytic disks in the boundary, Thesis (Ph.D.)–University of California, Los Angeles. 1998. 66 pp. ISBN: 978-0599-04528-6



\bibitem{McNeal}
J. D. McNeal, {\em A sufficient condition for compactness of the $\bar\partial$-Neumann operator},
J. Funct. Anal. \textbf{195} (2002), no. 1, 190--205.


\bibitem{NZ26} C. Neumayer, D. Zaitsev, {\em  Tower multitype: introduction, illustrative examples, and a computational perspective}, J. Geom. Anal. 36 (2026), no. 1, Paper No. 35, 20 pp.

\bibitem{ReedSimonIV}
M.~Reed and B.~Simon, Methods of Modern Mathematical Physics, IV: Analysis of Operators, Academic Press, New York--London, 1978.

\bibitem{SS06}
S. Şahutoğlu, E. J. Straube, {\em Analytic discs, plurisubharmonic hulls, and non-compactness of the $\bar\partial$-Neumann operator}, Math. Ann. 334 (2006), no. 4, 809–820.





\bibitem{Sibony}
N. Sibony, {\em Un exemple de domaine pseudoconvexe r\'egulier o\`u
l'\'equa\-tion $\bar\partial u=f$ n'ad\-met pas de solution born\'ee
pour $f$ born\'ee},
Invent. Math. \textbf{62} (1980), no.~2, 235--242.

\bibitem{Stout}
E. L. Stout, Polynomial Convexity,
Progress in Mathematics, vol.~261,
Birkh\"auser Boston, Boston, MA, 2007.



\bibitem{S04} E. J. Straube, {\em Geometric conditions which imply compactness of the $\bar\partial$-Neumann operator}, Ann. Inst. Fourier (Grenoble) 54 (2004), no. 3, 699–710.

\bibitem{S06} E. J. Straube, {\em Aspects of the $L^2$-Sobolev theory of the $\bar\partial$-Neumann problem}, in International Congress of Mathematicians, Vol. II, Eur. Math. Soc., Zürich 2006, pp. 1453–1478.

\bibitem{S10} E. J. Straube, Lectures on the $L^2$-Sobolev Theory of the $\bar\partial$-Neumann Problem, ESI Lectures in Mathematics and Physics, European Mathematical Society (EMS), Zürich, 2010.





\bibitem{WYZ26}
Q. Wang, Y. Yuan, X. Zhang, {\em Analytic discs and compactness of the $\bar\partial$-Neumann operator}, arXiv:2609.01561

\bibitem{Z24} D. Zaitsev, {\em Tower multitype and global regularity of the $\bar\partial$-Neumann operator}, arXiv:2405.02836

\bibitem{Z21}
A. Zimmer, {\em Compactness of the $\bar\partial$-Neumann problem on domains with bounded intrinsic geometry}, J. Funct. Anal. 281 (2021), no. 1, Paper No. 108992, 47 pp.




\end{thebibliography}
\end{document}